\documentclass[12pt,reqno]{amsart}
\usepackage{amsfonts, amsbsy, amsmath, amssymb, mathtools, amsthm,ragged2e}
\usepackage{amscd}
\usepackage{color,enumerate}
\usepackage{breqn}
\usepackage{bm}
\usepackage{pgfplots}
\pgfplotsset{compat=1.15}
\usepackage{tikz}
\definecolor{basecol}{RGB}{31,78,121}
\definecolor{whiskcol}{RGB}{200,70,20}
\usepackage{tikz-cd}
\usepackage{subcaption}
\usetikzlibrary{arrows}
\usepackage{verbatim}
\usepackage{graphicx}
\usetikzlibrary{matrix,calc}
\usepackage{caption}
\usepackage{hyperref}
\usepackage{float}
\usepackage[mathscr]{euscript}
\usepackage{mathrsfs}
\usepackage[margin=2.5cm]{geometry}
\usepackage{epsfig}

\newtheorem{thm}{Theorem}[section]
\newtheorem{lemma}[thm]{Lemma}

\newtheorem{corollary}[thm]{Corollary}
\newtheorem{prop}[thm]{Proposition}

\newtheorem{thm-con}[thm]{Theorem-Conjecture}
\numberwithin{equation}{section}

\theoremstyle{definition}

\newtheorem{notation}[thm]{Notation}

\newtheorem{exmp}[thm]{Example}

\newtheorem{setup}[thm]{Set-up}

\DeclareMathOperator{\supp}{supp}

\DeclareMathOperator{\Min}{Min}
\DeclareMathOperator{\Ass}{Ass}

\newcommand{\G}{\mathcal{G}}

\def\l{\left(}
\def\r{\right)}
\def\K{\mathbb{K}}

\usepackage{chngcntr}

\counterwithout{equation}{section}

\begin{document}
\title{Associated Primes of Powers of Generalized Edge Ideals}
\author[Paromita Bordoloi]{Paromita Bordoloi}
\email{2022rma0026@iitjammu.ac.in}
\address{Department of Mathematics, Indian Institute of Technology Jammu, J\&K, India - 181221.}

\author[Rajiv Kumar]{Rajiv Kumar}
\email{rajiv.kumar@iitjammu.ac.in}
\address{Department of Mathematics, Indian Institute of Technology Jammu, J\&K, India - 181221.}

\date{\today}

\subjclass[2020]{Primary 13C70 05E40; Secondary 13A70, 05C22, 05C25}

\keywords{associated primes, generalized edge ideal, normally-torsion freeness, symbolic power}

\maketitle
\begin{abstract}
Let $I$ be a generalized edge ideal whose underlying simple graph $G$ is multi-whiskered on a simple graph $H$. Under suitable assumptions on the weights of the vertices, we give a complete description of the associated primes of $I$. We prove that $I$ is normally torsion-free if and only if $H$ is bipartite. This extends a classical result of Simis, Vasconcelos and Villarreal to a class of non-square-free
monomial ideals which may have embedded associated primes. Furthermore, when $H$ is bipartite, we show that
$\operatorname{Ass}(I^t)=\operatorname{Ass}(I)$ for every $t\geq 1$. Consequently, $I^{\langle t\rangle}=I^t$ for every $t\geq 1$, where $I^{\langle t\rangle}$ denotes the $t$-th symbolic power of $I$ with respect to all its associated primes.
\end{abstract}

\section{Introduction}

Let $S = \K[x_1,\ldots,x_n]$ be a polynomial ring over a field $\K$, and $I$ be an ideal of $S$. A prime ideal $P\subseteq S$ is called an \emph{associated prime} of $I$ if there exists an element $v \in S$ such that
\(
I \colon v = P,
\)
where
\(
I\colon v=\{\,u\in S \mid uv\in I\,\}
\)
is the ideal quotient. The set of all associated primes of $I$ is denoted by $\Ass(I)$.
Suppose that
\[
I=\bigcap_{i=1}^{r}Q_i
\]
is a minimal primary decomposition of $I$, where each $Q_i$ is $P_i$-primary with $\sqrt{Q_i}=P_i$, the radicals $P_1,\ldots,P_r$ are pairwise distinct, and no $Q_i$ can be omitted from the decomposition. Then,
\[
\Ass(I)=\{P_1,\ldots,P_r\}.
\]
A prime ideal $P$ is called a \emph{minimal associated prime} ideal of $I$, if $I  \subseteq P$ and there is no prime ideal containing $I$ which is properly contained in $P$. We denote the set of minimal associated prime ideals of $I$ by $\Min(I)$. An associated prime of $I$ that properly contains another associated prime of $I$ is called an \emph{embedded associated prime} ideal of $I$. For an ideal $I \subseteq S$ and an integer $t \geq 1$, let $\Ass(I^t)$ denote the set of associated prime ideals of $I^t$. Brodmann~\cite{Brodmann1979} proved that the sets $\Ass(I^t)$ stabilize for all sufficiently large $t$, that is, there exists a positive integer $t_0$ such that $\Ass(I^t)=\Ass(I^{t_0})$
for every $t \geq t_0$. Motivated by this result, it is natural to determine the sets $\Ass(I^t)$ for each $t \geq 1$. This problem is difficult even when $I$ is a square-free monomial ideal; see~\cite{francisco2011colorings,ha2010embedded,morey2012edge}.

\par
Let $G$ be a simple graph with a finite vertex set $V =\{1, \ldots , n\}$ together
with a family of subsets of $V$ of cardinality two called edges. The sets of vertices and edges of $G$ are denoted by $V(G)$ and $E(G)$ respectively. The edge ideal of $G$,
denoted by $I(G)$, is the ideal of $S$ generated by all square-free monomials $x_ix_j$ such that
$\{i,j\} \in E(G)$. By abuse of notation, we sometimes write $\{x_i,x_j\}\in E(G)$, instead of $\{i,j\}\in E(G)$. 
In the case of edge ideals, the associated prime ideals of powers were first determined algorithmically in~\cite{ChenMoreySung2002} and later given a complete combinatorial description in~\cite{lam2019associated}. Further developments in the study of associated primes of powers of edge ideals can be found in~\cite{martinez2012associated, hien2015saturation, lam2019associated}, to name a few. 
\par
Moving beyond edge ideals, recently, Das \cite{das2024equality} introduced the class of generalized edge ideals associated with a simple graph by assigning relative weights to the vertices corresponding to each edge. 
 Let $W=(w_{i,j})_{1\le i,j\le n}$
be an $n\times n$ matrix with non-negative integer entries such that
 $w_{i,j}=0$ if and only if $w_{j,i}=0$ for all $1\le i,j\le n$. Let $G(W)$ be the underlying simple graph associated with $W$, where $V(G(W))=\{x_1,\ldots,x_n\}$,
 and $\{x_i,x_j\}$ is an edge of $G(W)$ if and only if $w_{i,j}\neq 0$. The generalized edge ideal of $W$ is defined by
 \[
I(W):=\left(
 x_i^{w_{i,j}}x_j^{w_{j,i}}
 :\,
 \{x_i,x_j\}\in E(G(W))
 \right),
 \]
 where $E(G(W))$ denotes the edge set of $G(W)$.
This notion simultaneously generalizes edge ideals of simple graphs and edge ideals of weighted oriented graphs.  To know about edge ideals of weighted oriented
graphs in detail, see \cite{gimenez2018symbolic, ha2019edge, Pitones_Reyes_Toledo_2019}.

\par
A simple graph $G$ is said to be a \textit{whiskered graph} if there is an induced subgraph $H$ of $G$ such that $G$ can be obtained by attaching a whisker to each vertex of $H$. We generalize this construction by
allowing multiple whiskers to be attached to each vertex of $H$; we call the resulting graph a \emph{multi-whiskered graph}. Note that every multi-whiskered graph contains an induced whiskered subgraph obtained by
selecting one whisker at each vertex of $H$.
In this article, we study generalized edge ideals whose underlying simple graph is a multi-whiskered graph. Under certain assumptions on the weights of the vertices, we determine all the associated primes of generalized edge ideals associated with multi-whiskered graph. When the induced graph $H$ is bipartite, that is when the graph $H$ has no odd cycles, we
further determine the associated primes of all its powers. Interestingly, the study of associated
primes of powers of ideals is closely related to questions concerning normal torsion-freeness and the comparison of ordinary and symbolic powers.  An ideal \(I \subseteq S\) is called \emph{normally torsion-free} if \(\operatorname{Ass}(I^t)\subseteq\operatorname{Ass}(I)\) for every \(t\geq1\).
\par
The equality of symbolic and ordinary powers of monomial ideals has been investigated extensively over the past few decades. For an ideal \(I\subseteq S\) and an integer \(t\geq1\), its symbolic power with respect to the minimal primes is defined by
$$
I^{(t)}
=
\bigcap_{\mathfrak p\in\operatorname{MinAss}(I)}
\left(I^tS_{\mathfrak p}\cap S\right).
$$
An ideal \(I\) is called a Simis ideal if \(I^{(t)}=I^t\) for every \(t\geq1\). The Mendez–Pinto–Villarreal conjecture, \cite[Conjecture 5.7]{mendez2025symbolic} asserts that a Simis monomial ideal with no embedded associated primes and with minimal irreducible primary decomposition is obtained from a square-free Simis ideal by a standard linear weighting; see \cite[Section 4]{mendez2025symbolic} for this notion. This conjecture was established for support-2 monomial ideals in \cite[Theorem 2.3]{bordoloi2026support}, and for support-3 monomial ideals and the class of monomial ideals associated with simplicial forests considered in \cite[Theorems 3.10 and 2.3]{bordoloi2026mendez}. Understanding the structure of Simis monomial ideals beyond these restrictions remains a challenging problem.
In the present article, the ideals under consideration are support-$2$ and may have embedded associated primes. We therefore consider the notion of symbolic powers with respect to all associated primes, defined by
$$
I^{\langle t\rangle}
=
\bigcap_{\mathfrak p\in\operatorname{Ass}(I)}
\left(I^tS_{\mathfrak p}\cap S\right),
\qquad t\geq1;
$$
see \cite{cooper2017symbolic}. One has \(I^t\subseteq I^{\langle t\rangle}\subseteq I^{(t)}\), and the two notions of symbolic powers coincide when \(I\) has no embedded associated primes. Our results
provide a class of generalized edge ideals for which $I^{\langle t \rangle} = I^t$; see Corollary~\ref{cor:normal-torsion-free}. The classical theorem of Simis, Vasconcelos and Villarreal~\cite[Theorem~5.9]{SimisVasconcelosVillarreal1994} says that the edge ideal $I(G)$ of a graph $G$ is \emph{normally torsion-free} if and only if $G$ is bipartite. In this spirit, we study an analogue of this theorem for non-square-free ideals that may have embedded associated primes (Proposition~\ref{thm:normal-torsion-free}).

\par
We now describe the class of generalized edge ideals considered in this article and outline our main results. Let $I$ be a generalized edge ideal whose underlying simple graph $G$ is
multi-whiskered on a simple graph $H$ without isolated vertices. We assume that the vertices of $H$ have uniform weights in $H$. More precisely, for each vertex $x_i$ of $H$, the weight of $x_i$ with respect to its neighbours in $H$ is independent of the choice of the neighbour. Furthermore, we assume that the weight of $x_i$ with respect to any whisker attached to
it does not exceed its uniform weight in $H$. These assumptions are stated precisely in Set-up~\ref{Setup:1}. The article is organized as follows.
In Section~\ref{sec:pre}, we recall the necessary definitions,
introduce notation, and collect some preliminary results.
In Section~\ref{sec:AssPrimes}, we study the colon ideals of
$I$ and establish several properties of its associated primes.
Using these results, we give a complete characterization of
the associated primes of $I$
(Theorem~\ref{thm:MutiWhisker}).
In Section~\ref{sec:AssPrimesPowers}, we first establish
the strong persistence property of associated primes for
a class of monomial ideals. We then prove that if
$H$ is bipartite, then
$\operatorname{Ass}(I^t)=\operatorname{Ass}(I)$ for every $t\geq 1$
(Theorem~\ref{thm:AssPrimes_Powers}).
We conclude the article by showing that $I$ is normally
torsion-free if and only if $H$ is bipartite (Proposition~\ref{thm:normal-torsion-free}). 

\section{Preliminaries}\label{sec:pre}

A simple graph $G$ is said to be a \textit{whiskered graph} if there is an induced subgraph $H$ of $G$ such that $G$ can be obtained by putting `whiskers' or leaves on each of the vertices of $H$.
More formally, $G$ is a whiskered graph if $V(G)=\{x_1,\ldots , x_m, y_1,\ldots , y_m\}$ and $H$ is an induced subgraph on $\{x_1,\ldots , x_m\}$ such that $E(G)=E(H)\cup \{\{x_1,y_1\}, \ldots , \{x_m,y_m\}\}$.
We now generalize this construction by allowing multiple whiskers at each vertex of $H$: for each $x_i \in V(H)$, attach $k_i \ge 1$ number of whiskers $\{x_i,y_{i_1}\}, \ldots,\{x_i, y_{i_{k_i}}\}$ on $x_i$.
We call such a graph a \emph{multi-whiskered graph}. Thus, the edge set of a multi-whiskered graph $G$ on the induced subgraph $H$ can be written as 
\[
E(G)=E(H)\cup \bigcup_{i=1}^m\big\{\{x_i,y_{i_1}\},\ldots,\{x_i,y_{i_{k_i}}\}\big\}.
\]
For a vertex $x_i\in V(H)$, let $N_H(x_i)$ denote the set of all
vertices of $H$ adjacent to $x_i$, that is, $N_H(x_i)=\{x_\ell \in V(H):\{x_i,x_\ell\}\in E(H)\}$.
We refer to $N_H(x_i)$ as the open neighborhood of $x_i$ in $H$, and denote the closed neighborhood of $x_i$ in $H$ by
$N_H[x_i]=N_H(x_i)\cup\{x_i\}$. 
Similarly, for the graph $G$, we use $N_G(x_i)$ and $N_G[x_i]$ to denote the corresponding open and closed neighborhoods of $x_i$ in the graph $G$, respectively.
With the aid of the above conventions, let
\[
I \subseteq \K\big[x_1,\ldots,x_m,\{y_{i_j}:1\le i\le m,\ 1\le j\le k_i\}\big]
\]
be a generalized edge ideal whose underlying simple graph
$G=G_I$ is multi-whiskered on the induced subgraph $H$. For $1 \le i \le m$ and $1 \le j \le k_i$, we fix the following notation:
\begin{itemize}
    \item $\alpha_{i_j}$ is the weight of $x_i$ with respect to $y_{i_j}$.
    \item $\beta_{i_j}$ is the weight of $y_{i_j}$ with respect to $x_i$.
    \item $w_{i,\ell}$ is the weight of $x_i$ with respect to $x_\ell$ where $\{x_i,x_\ell\} \in E(H)$.
    \item  For $z \in V(G)$, $\nu_z(u)$ denotes the exponent of a variable $z$ in a monomial $u$. More precisely, $\nu_{z}(u):=\max\{a\in\mathbb{N}\mid z^a\mid u\}$. 
    \item For a monomial $u$ in $S$, $\supp(u)$ is the set of variables dividing $u$.
\end{itemize}
Then, \[
I= \l x_i^{w_{i,\ell}}x_\ell^{w_{\ell,i}}: \{x_i,x_\ell\}\in E(H) \r + \l x_i^{\alpha_{i_j}}y_{i_j}^{\beta_{i_j}}: 1\le i\le m,\ 1\le j\le k_i \r.
\]
Corresponding to an edge $\{x_i,x_\ell\}$ of $H$, we refer to $x_i^{w_{i,\ell}}x_\ell^{w_{\ell,i}}$ as an \textit{edge generator} of $I$. Similarly, we say $x_i^{\alpha_{i_j}}y_{i_j}^{\beta_{i_j}}$ is a \textit{whisker generator} of $I$ corresponding to a whisker edge $\{x_i,y_{i_j}\}$ of $G$.

For an ideal $I\subseteq S$ and a monomial $v\in S$, the \emph{colon ideal} of $I$ with respect to $v$ is defined by
\[
I:v=\{\,f\in S : fv\in I\,\}.
\]
Let $\G(I)$ be the minimal monomial generating set of $I$. Then, $\left\{u/\gcd(u,v):\,u\in\mathcal{G}(I)
\right\}$ is a generating set of $I \colon v$, see~\cite[Proposition 1.2.2]{herzog2011monomial}. In the present article, our approach relies on a detailed analysis of colon ideals together with the combinatorial structure of multi-whiskered graphs. We first establish several structural properties satisfied by associated primes and develop auxiliary results on colon ideals that allow us to reduce the computation of associated primes to simpler configurations.
\par
Let $I$ be a generalized edge ideal whose underlying simple graph $G$ is multi-whiskered on a simple graph $H$. 
By \cite[Proposition 3.1]{das2024equality}, the minimal primes of $I$
are precisely the minimal primes of the edge ideal of its underlying
simple graph. By ~\cite{villarreal1990cohen}, the minimal primes of the edge ideal of a simple graph correspond
to the minimal vertex covers of the graph. Now, let $x_i \in V(H)$ and for each $1 \le j \le k_i$, $y_{i_j}$ is a leaf vertex attached to $x_i$. Thus, every minimal vertex cover of $G$ contains either $x_i$ or $y_{i_j}$, but not both.
Consequently, if
$Q\in\Ass(I)\setminus\Min(I)$, then there exists a whisker edge $\{x_i,y_{i_j}\}$ of $G$ such that
$\langle x_i,y_{i_j}\rangle\subseteq Q$.
This observation serves as a starting point for our characterization of the associated prime ideals of $I^t$ for every $t \ge 1$.

\section{Associated Prime Ideals}\label{sec:AssPrimes}
In this section, we determine all the associated prime ideals of a class of generalized edge ideals associated with multi-whiskered graphs. We begin by recalling from \cite{bordoloi2026support} that a monomial ideal $I\subseteq S$ is called a \emph{support-$2$ monomial ideal} if $\mathcal{G}(I)\subseteq \{x_i^ax_j^b : 1\le i<j\le n,\; a,b\ge1\}$, where $\mathcal{G}(I)$ denotes the unique minimal system of monomial generators of $I$. If $I$ is a support-$2$ monomial ideal, then its
radical $\sqrt{I}$ is the edge ideal of a simple graph $G$, which is denoted by $G_I$ and is said to be the underlying simple graph of $I$.
For $\{x_i,x_j\}\in E(G_I)$, let $\nu_{i,j}$ denote the minimum exponent of $x_i$ among the minimal monomial generators of $I$ whose support is $\{x_i,x_j\}$.
The following proposition, proved in \cite[Proposition 3.1]{bordoloi2026support}, gives a sufficient condition on when a support-$2$ monomial ideal has an embedded associated prime.

\begin{lemma}[{\cite[Proposition 3.1]{bordoloi2026support}}] \label{lem:leaf}
Let $I$ be a support-$2$ monomial ideal and $G_I$ be its underlying simple graph. Suppose that there is $\{x_i,x_j\} \in E(G_I)$ that satisfies the property that any minimal vertex cover of $G_I$ either contains $x_i$ or $x_j$, but not both. If there is some minimal monomial generator $u \in \G(I)$ such that $x_i^{\nu_{i,j}+1} \mid u$ or $x_j^{\nu_{j,i}+1}\mid u$, then $I$ has an embedded associated prime.
\end{lemma}

\begin{proof}
        Without loss of generality, we can assume that $x_i^{\nu_{i,j}+1}\mid u$. Let us suppose that $u$ corresponds to $\{x_i,x_k\} \in E(G_I)$. We take $f=x_i^{\nu_{i,j}}x_k^{\nu_{k,i}}$. Note that $f\mid u$, $f\neq u$, and so $f\notin I$. Now, let $P$ be any minimal prime ideal of $I$ and $Q(P)$ denote the corresponding primary component . If $x_i\in P$ then by the given condition, $x_j\notin P$, and therefore, $x_i^{\nu_{i,j}}\in Q(P)$. On the other hand, if $x_i\notin P$, then $x_k\in P$, and so $x_k^{\nu_{k,i}}\in Q(P)$. Thus, in any case $f\in Q(P)$, and hence, $f\in I^{(1)}$. This implies that $I$ has an embedded associated prime.  
\end{proof}

Note that the class of generalized edge ideals forms a subclass of the class of support-$2$ monomial ideals. Let $I$ be a generalized edge ideal associated with a multiple whiskered graph $G$ on the induced subgraph $H$. Since each $y_{i_j}$ is a leaf vertex of $G$, for every $P\in\Min(I)$, we have $\{x_i,y_{i_j}\}\not\subseteq P$ for all $1\le i\le m$ and $1\le j\le k_i$. Thus, by Lemma~\ref{lem:leaf}, if $\alpha_{i_j}<w_{i,\ell}$ for some $1\le j\le k_i$ and some $\{x_i,x_\ell\}\in E(H)$, then $I$ has an embedded associated prime. In this article we are interested precisely in ideals of this type, whose associated primes need not be minimal. For the remainder of this article, we work under the following setup.
\begin{setup}\label{Setup:1}
       Let $I \subseteq \K\big[x_1,\ldots,x_m,\{y_{i_j}:1\le i\le m,\ 1\le j\le k_i\}\big]$ be a generalized edge ideal whose underlying simple graph $G$ is multi-whiskered on the induced subgraph $H$. Assume throughout that $H$ has no isolated vertices. Recall that we write
    \[ 
    I= \l x_i^{w_{i,\ell}}x_\ell^{w_{\ell,i}}: \{x_i,x_\ell\}\in E(H) \r + \l x_i^{\alpha_{i_j}}y_{i_j}^{\beta_{i_j}}: 1\le i\le m,\ 1\le j\le k_i \r.
    \]
    For $1 \le i \le m$, assume without loss of generality that
\[
\alpha_{i_1}\le \cdots \le \alpha_{i_{k_i}}
\]
Assume further that, for each $x_i\in V(H)$ and
$\{x_i,x_\ell\}\in E(H)$, the weight of $x_i$ with respect to
$x_\ell$ is independent of the choice of $x_\ell$. Thus, we write $w_{i,\ell}=w_i$ for every $x_\ell \in N_H(x_i)$.
Furthermore, assume that $\alpha_{i_{k_i}}\le w_i$ for every $1\le i\le m$.
\end{setup}

To illustrate the class of ideals described above, we consider the following example.

\medskip
\noindent
\begin{minipage}[c]{0.65\textwidth}
\begin{exmp}\label{eg:ideal}
Let
\[
I=(x_1^3x_2^3,x_2^3x_3,x_3x_1^3,
x_1y_{1_1},x_1^2y_{1_2},
x_2^2y_{2_1},x_3y_{3_1})
\]
be a generalized edge ideal in the ring
\[
\K[x_1,x_2,x_3,y_{1_1},y_{1_2},y_{2_1},y_{3_1}].
\]
The underlying simple graph $G$ of $I$ is multi-whiskered on
the triangle $H$ with vertex set $\{x_1,x_2,x_3\}$.
The vertex $x_1$ has two whiskers attached to it, while
$x_2$ and $x_3$ each have one. Thus,
$k_1=2$ and $k_2=k_3=1$. Here
$w_1=3,~w_2=3,~w_3=1$, and
$\alpha_{1_1}=1,~\alpha_{1_2}=2,~
\alpha_{2_1}=2,~\alpha_{3_1}=1$,
while $\beta_{i_j}=1$ for all
$1\leq i\leq 3$ and $1\leq j\leq k_i$.
The graph $G$ is shown in Figure~\ref{fig:triangle},
where the edges of $H$ are drawn solid and the whiskers dashed.
\end{exmp}
\end{minipage}
\hfil
\begin{minipage}[c]{0.27\textwidth}
\centering
\begin{tikzpicture}[scale=0.5,
  basev/.style={circle, draw=basecol, fill=basecol!12,
  thick, minimum size=8mm, inner sep=0pt, text=basecol},
  whiskv/.style={rectangle, rounded corners=1pt,
  draw=whiskcol, fill=whiskcol!12, thick,
  minimum size=7mm, inner sep=1pt, text=whiskcol},
  baseedge/.style={basecol, very thick},
  whiskedge/.style={whiskcol, thick, dashed}
]
  \node (x1) at (0,0) {$x_1$};
  \node (x2) at (5,0) {$x_2$};
  \node (x3) at (2.5,4) {$x_3$};

  \node (y11) at (-2.6,-1.9) {$y_{1_1}$};
  \node (y12) at (-3.1,1.5) {$y_{1_2}$};
  \node (y21) at (7.6,-1.9) {$y_{2_1}$};
  \node (y31) at (2.5,6.6) {$y_{3_1}$};

  \draw[baseedge] (x1) -- (x2);
  \draw[baseedge] (x2) -- (x3);
  \draw[baseedge] (x3) -- (x1);

  \draw[whiskedge] (x1) -- (y11);
  \draw[whiskedge] (x1) -- (y12);
  \draw[whiskedge] (x2) -- (y21);
  \draw[whiskedge] (x3) -- (y31);
\end{tikzpicture}
\captionof{figure}{}
\label{fig:triangle}
\end{minipage}

\medskip
\begin{notation}
Let $S = \K\big[x_1,\ldots,x_m,\{y_{i_j}:1\le i\le m,\ 1\le j\le k_i\}\big]$. For the remainder of this section, unless otherwise stated, we fix $I \subseteq S$ to be a generalized edge ideal whose underlying simple graph $G$ is multi-whiskered on the induced subgraph $H$ defined in
Set-up~\ref{Setup:1}.
\end{notation}

The next set of lemmas are crucial in characterizing all the associated primes of $I$.
\begin{lemma}\label{Exponent_Lemma_1}
Let $I \subseteq S$ be an ideal as defined in Set-up~\ref{Setup:1} and $x_i\in V(H)$. For a monomial $v$ in $S$, the following assertions hold.
    \begin{enumerate}\rm
        \item If $u$ is a monomial in $I \colon v$ and $x_i^{w_i} \mid v$, then $\dfrac{u}{x_i^{\nu_{x_i}(u)}} \in I \colon v$.
        \item If $u$ is a monomial in $I \colon v$ and $y_{i_j}^{\beta_{i_j}} \mid v$ for some $1 \le j \le k_i$, then $\dfrac{u}{y_{i_j}^{\nu_{y_{i_j}}(u)}} \in I \colon v$.
    \end{enumerate}
\end{lemma}
\begin{proof}
    $(1)$ Since $u\in I:v$, we have $uv=u_1w$ for some $u_1\in\mathcal G(I)$ and a monomial $w\in S$. Firstly, assume that $x_i\mid u_1$. Then, $\nu_{x_i}(u_1)\le w_i$ as $\alpha_{i_j} \le w_i$ for each $1 \le j \le k_i$.
    Since $\nu_{x_i}(u)+ \nu_{x_i}(v) = \nu_{x_i}(u_1)+\nu_{x_i}(w)$ and $\nu_{x_i}(v) \ge w_i$, we obtain
    $\nu_{x_i}(u)\le\nu_{x_i}(w)$.
    Therefore $x_i^{\nu_{x_i}(u)}\mid w$, which implies that $\dfrac{u}{x_i^{\nu_{x_i}(u)}}v = u_1 \dfrac{w}{x_i^{\nu_{x_i}(u)}}$. Thus, $\dfrac{u}{x_i^{\nu_{x_i}(u)}}v\in I$ and hence $\dfrac{u}{x_i^{\nu_{x_i}(u)}}\in I \colon v$.
    Next, if  $x_i\nmid u_1$, then $\nu_{x_i}(u_1)=0$, and therefore $\nu_{x_i}(w)=\nu_{x_i}(u) + \nu_{x_i}(v)$. 
    Thus, $x_i^{\nu_{x_i}(u)}\mid w$, and consequently $\dfrac{u}{x_i^{\nu_{x_i}(u)}}\in I:v$.

\smallskip
     \noindent
    $(2)$ Since $u\in I:v$, we have  $uv=u_1w$
for some $u_1\in\mathcal G(I)$ and a monomial $w\in S$.
Assume first that $y_{i_j}\mid u_1$. Since $\{x_i,y_{i_j}\}$ is a leaf edge of $G$ with leaf vertex $y_{i_j}$, we have $u_1=x_i^{\alpha_{i_j}}y_{i_j}^{\beta_{i_j}}$.
As $\nu_{y_{i_j}}(u)+\nu_{y_{i_j}}(v) = \beta_{i_j}+\nu_{y_{i_j}}(w)$ and $\nu_{y_{i_j}}(v)\ge \beta_{i_j}$, it follows that
$\nu_{y_{i_j}}(u)\le\nu_{y_{i_j}}(w)$.
Therefore, $y_{i_j}^{\nu_{y_{i_j}}(u)}\mid w$ and a similar argument following part $(1)$ implies that $\dfrac{u}{y_{i_j}^{\nu_{y_{i_j}}(u)}}\in I:v$. 
Now suppose that $y_{i_j}\nmid u_1$. Then,
$\nu_{y_{i_j}}(u_1)=0$,
and consequently
$\nu_{y_{i_j}}(w) = \nu_{y_{i_j}}(u)+\nu_{y_{i_j}}(v)$.
Thus $y_{i_j}^{\nu_{y_{i_j}}(u)}\mid w$,
and therefore $\dfrac{u}{y_{i_j}^{\nu_{y_{i_j}}(u)}}\in I:v$.
\end{proof}

The following lemma establishes necessary conditions on the vertices of a multi-whiskered graph $G$ that can belong to an associated prime of $I$.

\begin{lemma}\label{lem1:embdprimes}
Let $I \subseteq S$ be an ideal as defined in Set-up~\ref{Setup:1} and $x_i\in V(H)$. If $Q\in\Ass(I)$, then the following hold.
\begin{enumerate}\rm
    \item If $\alpha_{i_j}=w_i$ for some $1\le j\le k_i$, then $\l x_i,y_{i_j}\r \not\subseteq Q$.
    \item If $y_{i_{k_i}}\in Q$, then $N_H[x_i]\not\subseteq Q$.
    \item $N_G[x_i]\not\subseteq Q$.
    \item If $y_{i_j}\in Q$ for some $1\le j\le k_i$, then $y_{i_\ell}\in Q$ for every $1\le \ell\le j$.
\end{enumerate}
\end{lemma}
\begin{proof}
Notice that as $Q\in\Ass(I)$, there exists a monomial $v\in S\setminus I$ such that $Q = I \colon v$. 

\smallskip
\noindent 
$(1)$ Assume that $y_{i_j}\in Q$. Since $Q=I \colon v$, we have $y_{i_j}v\in I$.
Thus, there exist $u_1\in\G(I)$ and a monomial $w$ in $S$ such that $y_{i_j}v=u_1w$. Firstly, if $y_{i_j}\mid w$, then $v = u_1\dfrac{w}{y_{i_j}}\in I$,
which implies that $I \colon v = \l 1 \r$. This is an impossibility as $Q$ is a proper ideal of $S$. Therefore, we may assume that $y_{i_j}\nmid w$ and therefore $y_{i_j}\mid u_1$. Since $\{x_i,y_{i_j}\}$ is a leaf edge of $G$ with leaf vertex $y_{i_j}$, we obtain $u_1=x_i^{\alpha_{i_j}}y_{i_j}^{\beta_{i_j}}$. Now if $\alpha_{i_j}=w_i$, then $u_1=x_i^{w_i}y_{i_j}^{\beta_{i_j}}$, and therefore
$x_i^{w_i}\mid v$. Now, assume that $x_i\in Q = I \colon v$. Then, applying Lemma~\ref{Exponent_Lemma_1}(1) with $u=x_i$, we obtain
$\dfrac{x_i}{x_i}=1\in I:v$, which is not possible because $I:v=Q$ is a proper ideal of $S$. Hence, $x_i\notin Q$.
Consequently, $\l x_i,y_{i_j}\r\not\subseteq Q$.

\smallskip
\noindent
$(2)$ We consider the following two cases. Firstly, if $\alpha_{i_{k_i}}=w_i$, then $(1)$ implies that $ (x_i,y_{i_{k_i}})\not\subseteq Q$. In this case if $y_{i_{k_i}} \in Q$, then $x_i \notin Q$ and we are done.
Secondly, assume that $\alpha_{i_{k_i}}<w_i$. Suppose, for a contradiction, that
$y_{i_{k_i}}\in Q$
and
$N_H[x_i]\subseteq Q$.
As $x_i\in Q$, we have
$x_iv\in I$.
Hence, there exists $u_1\in\mathcal G(I)$ such that
$u_1\mid x_iv$ and $x_i \mid u_1$.
If
$u_1=x_i^{\alpha_{i_j}}y_{i_j}^{\beta_{i_j}}$
for some $1\le j\le k_i$, then
$x_i^{\alpha_{i_j}-1}y_{i_j}^{\beta_{i_j}}\mid v$.
Again, since $y_{i_{k_i}}\in Q$, we have
$y_{i_{k_i}}v\in I$.
As $\{x_i,y_{i_{k_i}}\}$ is a leaf edge of $G$ with leaf vertex $y_{i_{k_i}}$, it follows that
$x_i^{\alpha_{i_{k_i}}}y_{i_{k_i}}^{\beta_{i_{k_i}}-1}\mid v.$
Since $\alpha_{i_{k_i}}\ge\alpha_{i_j}$, we obtain
$x_i^{\alpha_{i_j}}y_{i_j}^{\beta_{i_j}}\mid v$. As $x_i^{\alpha_{i_j}}y_{i_j}^{\beta_{i_j}} \in \G(I)$ we obtain $v\in I$ which is a contradiction.
Thus, we may assume that
$u_1=x_i^{w_i}x_\ell^{w_\ell}$
for some $x_\ell\in N_H(x_i)$. Consequently,
$x_i^{w_i-1}x_\ell^{w_\ell}\mid v$.
Since $x_\ell\in N_H[x_i]\subseteq Q$, we have
$x_\ell\in I:v$.
However, as $x_\ell^{w_\ell}\mid v$, Lemma~\ref{Exponent_Lemma_1}(1) yields
$1=\dfrac{x_\ell}{x_\ell}\in I:v$,
which is an impossibility as $v \notin I$. Thus,
$x_\ell\notin Q$,
contradicting the assumption that $N_H[x_i]\subseteq Q$.

\smallskip
\noindent $(3)$ The proof directly follows from $(2)$. 

\smallskip
\noindent $(4)$
Let $y_{i_j}\in Q=I:v$ for some $1 \le j \le k_i$. Then, we have $x_i^{\alpha_{i_j}}y_{i_j}^{\beta_{i_j}-1}\mid v$. Since $\alpha_{i_\ell}\le\alpha_{i_j}$ for every $\ell\le j$, it follows that $x_i^{\alpha_{i_\ell}}\mid v$. Hence, $x_i^{\alpha_{i_\ell}}y_{i_\ell}^{\beta_{i_\ell}} \mid
y_{i_\ell}^{\beta_{i_\ell}}v$. As $x_i^{\alpha_{i_\ell}}y_{i_\ell}^{\beta_{i_\ell}}\in\mathcal G(I)$, we obtain $y_{i_\ell}^{\beta_{i_\ell}}v\in I$, and therefore $y_{i_\ell}^{\beta_{i_\ell}}\in I:v=Q$. Since $Q$ is a prime ideal, it follows that $y_{i_\ell}\in Q.$

\end{proof}
Now, we introduce the following notation, which is further used in the statement and proof of the theorem. We establish two auxiliary lemmas that is again used to streamline the proof of the main result.
\begin{notation}\label{not:breakpoints}
Let $I$ be the ideal defined in Set-up~\ref{Setup:1} and $P\in\Min(I)$. We define the set of \emph{admissible breakpoints} of $P$ by
\[
\mathcal D_P
=
\left\{
 i_t:
 x_i\in P,\ 1\le t<k_i,\
 \alpha_{i_t}<\alpha_{i_{t+1}}
\right\}
\cup
\left\{
 i_{k_i}:
 x_i\in P,\
 \alpha_{i_{k_i}}<w_i,\
 N_H(x_i)\not\subseteq P
\right\},
\]
i.e., firstly we fix $x_i \in P$. Then, for $t<k_i$, the index $i_t$ is admissible in $\mathcal D_P$ only when
$\alpha_{i_t}<\alpha_{i_{t+1}}$. The terminal whisker index $i_{k_i}$
is admissible in $\mathcal D_P$ only when $\alpha_{i_{k_i}}<w_i$ and
$N_H(x_i)\not\subseteq P$.
\end{notation}

\begin{lemma}\label{lem:onlyif_part}
Let $P\in\Min(I)$ and $Q\in\Ass(I)$ with $P\subseteq Q$. Then, there exist a set
$U\subseteq\{i:x_i\in P\}$
and, for each $i\in U$, an integer $t_i$ such that $i_{t_i}\in\mathcal D_P$ and
\[
Q
=
P+
\bigl(y_{i_1},\ldots,y_{i_{t_i}}:i\in U\bigr).
\]
\end{lemma}

\begin{proof}
If $Q=P$, take $U=\emptyset$. Assume that $P\subsetneq Q$.
We first show that if $x_i\in Q$, then $x_i\in P$.
Suppose, on the contrary, that $x_i\in Q\setminus P$.
Since $P$ corresponds to a minimal vertex cover of $G$
and $x_i\notin P$, every neighbour of $x_i$ belongs to $P$. Hence $N_G(x_i)\subseteq P\subseteq Q$, contradicting Lemma~\ref{lem1:embdprimes}(3) as $x_i \in Q$. Consequently, every variable in $Q\setminus P$ is a whisker variable. Let $i$ be such that $y_{i_j}\in Q\setminus P$ for some $j$. Since $P$ covers the edge $\{x_i,y_{i_j}\}$ and $y_{i_j}\notin P$, we have $x_i\in P$. Let
$t_i=\max\{j:y_{i_j}\in Q\}$.
By Lemma~\ref{lem1:embdprimes}(4),
$y_{i_1},\ldots,y_{i_{t_i}}\in Q$.
We claim that $i_{t_i}\in\mathcal D_P$. Suppose first that $t_i<k_i$. Write $Q=I:v$ with $v\notin I$. Since $y_{i_{t_i}}v\in I$ and $v\notin I$, the generator
$x_i^{\alpha_{i_{t_i}}}y_{i_{t_i}}^{\beta_{i_{t_i}}}$
must divide $y_{i_{t_i}}v$. Hence
$x_i^{\alpha_{i_{t_i}}}y_{i_{t_i}}^{\beta_{i_{t_i}}-1}\mid v$.
If $\alpha_{i_{t_i}}=\alpha_{i_{t_i+1}}$, then this gives
\[
x_i^{\alpha_{i_{t_i+1}}}y_{i_{t_i+1}}^{\beta_{i_{t_i+1}}}
\mid
y_{i_{t_i+1}}^{\beta_{i_{t_i+1}}}v.
\]
Thus $y_{i_{t_i+1}}^{\beta_{i_{t_i+1}}}\in I:v=Q$, and the primality of $Q$ yields $y_{i_{t_i+1}}\in Q$, contradicting the maximality of $t_i$. Therefore
$\alpha_{i_{t_i}}<\alpha_{i_{t_i+1}}$,
so $i_{t_i}\in\mathcal D_P$. Now suppose that $t_i=k_i$. Since $x_i,y_{i_{k_i}}\in Q$, Lemma~\ref{lem1:embdprimes}(1), together with $\alpha_{i_{k_i}}\le w_i$, gives
$\alpha_{i_{k_i}}<w_i$.
Moreover, Lemma~\ref{lem1:embdprimes}(2) gives
$N_H[x_i]\not\subseteq Q$.
As $x_i\in P\subseteq Q$, some $x_\ell\in N_H(x_i)$ lies outside $Q$, and hence outside $P$. Therefore $N_H(x_i)\not\subseteq P$, and again $i_{t_i}\in\mathcal D_P$. Finally, let $U$ be the set of indices $i$ for which $Q\setminus P$ contains a whisker variable at $x_i$. Thus, $Q=P+(y_{i_1},\dots,y_{i_{t_i}} : i\in U)$,
with $i_{t_i}\in\mathcal D_P$ for every $i\in U$, as required.
\end{proof}

\begin{lemma}\label{lem:if_part}
Let $P\in\Min(I)$ and $U\subseteq\{i:x_i\in P\}$. For each $i\in U$ choose $t_i \le k_i$ such that $i_{t_i}\in\mathcal D_P$ and set
\[
Q
=
P+
\bigl(y_{i_1},\ldots,y_{i_{t_i}}:i\in U\bigr).
\]
Then, $Q$  is an associated prime of $I$.
\end{lemma}

\begin{proof}
Write
\[
P_1=\{i:x_i\in P\},
\qquad
P_2=\{i:y_{i_s}\in P\text{ for every }1\le s\le k_i\}.
\]
Since $P$ is a minimal vertex cover of $G$, for every $1\le i\le m$, either $x_i\in P$ or $y_{i_s}\in P$ for all $1\le s\le k_i$, but not both. Hence $P_1\cap P_2=\emptyset$ and $P_1\cup P_2=[m]$.
For $1\le i\le m$, define a monomial $v_i$ as follows. If $i\in P_2$, then set
\[
v_i=x_i^{w_i}\prod_{s=1}^{k_i}y_{i_s}^{\beta_{i_s}-1}.
\]
If $i\in P_1\setminus U$, then set
\[
v_i=x_i^{\alpha_{i_1}-1}\prod_{s=1}^{k_i}y_{i_s}^{\beta_{i_s}}.
\]
If $i\in U$ and $t_i<k_i$, then set
\[
v_i
=
 x_i^{\alpha_{i_{t_i+1}}-1}
 \left(\prod_{s=1}^{t_i}y_{i_s}^{\beta_{i_s}-1}\right)
 \left(\prod_{s=t_i+1}^{k_i}y_{i_s}^{\beta_{i_s}}\right).
\]
Finally, if $i\in U$ and $t_i=k_i$, then set
\[
v_i=x_i^{w_i-1}\prod_{s=1}^{k_i}y_{i_s}^{\beta_{i_s}-1}.
\]
To show that $Q\in\Ass(I)$, it suffices to find a monomial
$v\notin I$ such that $I:v=Q$. Set
$v=\prod_{i=1}^{m}v_i$.
We first show that $v\notin I$. Since $I$ is a monomial ideal,
it suffices to show that none of its minimal generators divides $v$.
Let $u=x_i^{\alpha_{i_s}}y_{i_s}^{\beta_{i_s}}$ be a whisker
generator of $I$, where $1\leq i\leq m$ and $1\leq s\leq k_i$.
Since the variables $x_i$ and $y_{i_s}$ occur in $v$ only
through the factor $v_i$, we have $u\mid v$ if and only if
$u\mid v_i$. If $i\in P_2$, then
$\nu_{y_{i_s}}(v_i)=\beta_{i_s}-1<\beta_{i_s}$.
If $i\in P_1\setminus U$, then
$\nu_{x_i}(v_i)=\alpha_{i_1}-1<\alpha_{i_s}$.
Finally, suppose that $i\in U$. If $s\leq t_i$, then
$\nu_{y_{i_s}}(v_i)=\beta_{i_s}-1<\beta_{i_s}$.
Otherwise, $s>t_i$ and
$\nu_{x_i}(v_i)=\alpha_{i_{t_i+1}}-1
<\alpha_{i_{t_i+1}}\leq\alpha_{i_s}$. Thus, in all cases, $u\nmid v_i$ and hence $u\nmid v$.
Now, let $u=x_i^{w_i}x_j^{w_j}$ be an edge generator of $I$,
where $\{x_i,x_j\}\in E(H)$. By the construction of $v$,
we have $x_i^{w_i}\mid v$ if and only if $i\in P_2$.
Thus, if $u\mid v$, then $i,j\in P_2$, which implies that
$x_i,x_j\notin P$. This contradicts the fact that $P$
corresponds to a vertex cover of $G$. Hence, $v\notin I$.

We next prove that $Q\subseteq I:v$. Assume that $i\in P_2$. Then, for every $1 \le s \le k_i$,
$x_i^{\alpha_{i_s}}y_{i_s}^{\beta_{i_s}}\mid y_{i_s}v_i$
as $\alpha_{i_s}\le w_i$. Thus $y_{i_s}\in I:v$.
If $i\in P_1\setminus U$, then
$x_i^{\alpha_{i_1}}y_{i_1}^{\beta_{i_1}}\mid x_iv_i$,
and hence $x_i\in I:v$. Finally, assume that $i\in U$. Then, we have $i_{t_i} \in \mathcal D_P$. Now, if $t_i<k_i$, then $\alpha_{i_{t_i}}<\alpha_{i_{t_i+1}}$.
Thus, for every $s\le t_i$, we have
$\alpha_{i_s}\le\alpha_{i_{t_i}}\le\alpha_{i_{t_i+1}}-1$, and hence
$x_i^{\alpha_{i_s}}y_{i_s}^{\beta_{i_s}}\mid y_{i_s}v_i$.
Also,
$x_i^{\alpha_{i_{t_i+1}}}y_{i_{t_i+1}}^{\beta_{i_{t_i+1}}}\mid x_iv_i$.
Therefore $x_i,y_{i_1},\ldots,y_{i_{t_i}}\in I:v$.
Next, if $t_i=k_i$ then we have $\alpha_{i_{k_i}}<w_i$ and there is $x_\ell\in N_H(x_i)$ with $x_\ell\notin P$. Thus $\ell\in P_2$ and
$x_i^{w_i}x_\ell^{w_\ell}\mid x_iv_iv_\ell$. Moreover, $\alpha_{i_s}\le\alpha_{i_{k_i}}\le w_i-1$ for every $1 \le s \le k_i$, and therefore
$x_i^{\alpha_{i_s}}y_{i_s}^{\beta_{i_s}}\mid y_{i_s}v_i$. Thus $x_i, y_{i_s} \in I: v$.

To obtain the reverse inclusion $I \colon v \subseteq Q$, consider $u\in\mathcal G(I:v)$. On the contrary, assume that there exists a vertex $z \notin Q$ and $z \mid u$. Firstly, assume that $z = x_i$. Now, if $i \in P_1$, then $x_i \in Q$. This forces that $i \in P_2$. Then, we have $x_i^{w_i}\mid v$. By Lemma~\ref{Exponent_Lemma_1}(1), we obtain
$\dfrac{u}{x_i^{\nu_{x_i}(u)}}\in I:v$,
contradicting the minimality of $u$. Next, assume that $z = y_{i_s}$ for some $1 \le s \le k_i$. Again, if $i \in P_2$, then $y_{i_s} \in Q$. Thus, we must have $i \in P_1$. Then $y_{i_s}^{\beta_{i_s}}\mid v$, and Lemma~\ref{Exponent_Lemma_1}(2) gives the same contradiction. The same argument applies when $z = y_{i_s}$ where $i\in U$, $t_i<k_i$, and $s>t_i$. Hence every minimal generator of $I:v$ is supported on the variables generating $Q$, and therefore belongs to $Q$. Thus $I:v\subseteq Q$.
\end{proof}

With the above results in hand, we are now ready to prove the first main result of this article.
\begin{thm}\label{thm:MutiWhisker}

Let $I \subseteq \K\big[x_1,\ldots,x_m,
\{y_{i_j}:1\le i\le m,\ 1\le j\le k_i\}\big]$
be a generalized edge ideal whose underlying simple graph $G$
is multi-whiskered on the induced subgraph $H$, as in
Set-up~\ref{Setup:1}. Let $P\in\Min(I)$ and $Q$
be a prime ideal containing $P$. Then, $Q\in\Ass(I)$ if and only if there exist a set $U\subseteq\{i:x_i\in P\}$ and integers $t_i$ with $i\in U$ such that $i_{t_i}\in\mathcal D_P$ and
\[
Q
=
P+
\bigl(y_{i_1},\ldots,y_{i_{t_i}}:i\in U\bigr).
\]
\end{thm}

\begin{proof}
Firstly, suppose $Q\in\Ass(I)$. Then, by
Lemma~\ref{lem:onlyif_part}, $Q$ has the desired
form. Conversely, suppose that $Q$ is of the
given form. By Lemma~\ref{lem:if_part}, there
exists a monomial $v\in S\setminus I$ such that
$Q=I\colon v$. Hence $Q\in\Ass(I)$, as required.
\end{proof}

In Example~\ref{eg:ideal}, the ideal $I$ has four minimal primes, namely $P_1 = \l x_1,x_2,x_3\r$, $P_2 = \l x_1,x_2,y_{3_1} \r$, $P_3 = \l x_1,x_3,y_{2_1}\r$, and $P_4 = \l x_2,x_3,y_{1_1},y_{1_2}\r$.  
Consider $P=P_2$. Then,
$\mathcal D_P=\{1_1,1_2,2_1\}$.
By the above theorem, the embedded associated
primes of $I$ containing $P$ are precisely 
$Q_1 = P+(y_{1_1})$,
$Q_2 = P+(y_{1_1},y_{1_2})$,
$Q_3 = P+(y_{2_1})$,
$Q_4 = P+(y_{1_1},y_{2_1})$,
$Q_5 = P+(y_{1_1},y_{1_2},y_{2_1})$.

\section{Associated Prime Ideals of Powers}\label{sec:AssPrimesPowers}

In this section, we study the associated primes of powers of generalized edge ideals under the assumptions of Set-up~\ref{Setup:1}. We further assume that the induced subgraph $H$ is bipartite. Since these ideals may have embedded associated primes, it is natural to investigate
which prime ideals occur as associated primes of their powers and how they behave as the power increases.
To this end, we establish the persistence property for the associated primes of a class of monomial ideals.

\begin{lemma}\label{Persistence}
Let $I \subseteq \K[x_1, \ldots,x_m, y_1]$ be a monomial ideal and let $I= J + \l x_1^ay_1^b
\r$ with $a, b \ge 1$. Suppose that $y_1$ does not divide any minimal generator of $J$ and $a$ is the minimum exponent of $x_1$ among the minimal generators of $I$ divisible by $x_1$. Then, $I$ satisfies the strong persistence property of associated primes.
\end{lemma}

\begin{proof}
By \cite[Theorem~1.3]{HerzogQureshi2015}, it is enough to prove that
$I^{t+1}\colon I=I^t$ for every $t\ge 1$. If $u\in I^t$, then
$uI\subseteq I^{t+1}$. Thus, $u\in I^{t+1}\colon I$. Hence
$I^t\subseteq I^{t+1}\colon I$.
Conversely, let $u\in I^{t+1}\colon I$ be a monomial. Set $g=x_1^ay_1^b$. Since $ug\in I^{t+1}$, there exist
$u_1,\dots,u_{t+1}\in\mathcal{G}(I)$ and a monomial $w$ such that
$ug=u_1u_2\cdots u_{t+1}w$. Set $U=u_1u_2\cdots u_{t+1}$ and $d=\gcd(U,g)$.
Since $d$ divides $x_1^ay_1^b$, we have $d=x_1^cy_1^e$ with $0\le c\le a$
and $0\le e\le b$. Also note that, since $y_1$ does not divide any minimal
generator of $J$, the only element of $\mathcal{G}(I)$ that can be divisible
by $y_1$ is $g$. To show $u \in I^t$, we consider four cases according to whether $c$ and $e$ are
zero.

\smallskip
\noindent\textsc{Case 1.} $c=0$ and $e=0$. Then, $d=1$ and hence $U\mid u$ and $u\in I^{t+1}\subseteq I^t$.

\smallskip
\noindent\textsc{Case 2.} $c>0$ and $e=0$. Then, $x_1$ divides some $u_j$. By
the choice of $a$, we have $\nu_{x_1}(u_j)\ge a$, and hence $c=a$ and
$d=x_1^a$. Since $x_1^a\mid u_j$, we can write
\[
\frac{U}{d}=\frac{u_j}{x_1^a}\prod_{\ell\neq j}u_\ell ,
\]
so $\prod_{\ell\neq j}u_\ell$ divides $U/d$. As $\prod_{\ell\neq j}u_\ell$ is
a product of $t$ elements of $\mathcal{G}(I)$, we get $U/d\in I^t$.

\smallskip
\noindent\textsc{Case 3.} $c=0$ and $e>0$. This case cannot occur. Indeed,
$e>0$ means that $y_1$ divides some $u_j$, and then $u_j=g$. Hence $x_1^a$
divides $U$, which forces $c=a>0$.

\smallskip
\noindent\textsc{Case 4.} $c>0$ and $e>0$. As in Case~3, $y_1$ divides some
$u_j$, and so $u_j=g$. Then, $g\mid U$, which gives $d=g$ and
\[
\frac{U}{d}=\prod_{\ell\neq j}u_\ell\in I^t.
\]

In all possible cases $U/d\in I^t$, and since $U/d$ divides $u$, we obtain
$u\in I^t$. This shows that
$I^{t+1}\colon I\subseteq I^t$. Hence $I^{t+1}\colon I=I^t$ for every
$t\ge 1$, and $I$ satisfies the strong persistence property.
\end{proof}

\begin{corollary}\label{Cor:Persistence}
Let $I$ be as in Set-up~\ref{Setup:1}. Then, $I$ satisfies the strong
persistence property of associated primes.
\end{corollary}

\begin{proof}
Fix a vertex $x_i$ of $H$ and consider the whisker generator
$g=x_i^{\alpha_{i_1}}y_{i_1}^{\beta_{i_1}}$. Let $J$ be the ideal generated
by all the other minimal generators of $I$, so that $I=J+\langle g\rangle$.
We verify the hypotheses of Lemma~\ref{Persistence} with $x_i$, $y_{i_1}$,
$\alpha_{i_1}$ and $\beta_{i_1}$ in place of $x_1$, $y_1$, $a$ and $b$,
respectively. First, we have $\alpha_{i_1},\beta_{i_1}\ge 1$. Second, notice that the variable $y_{i_1}$ occurs
only in the generator $g$. Thus, it does not divide any minimal generator of
$J$. Third, the minimal generators of $I$ divisible by $x_i$ are the whisker
generators $x_i^{\alpha_{i_s}}y_{i_s}^{\beta_{i_s}}$ with $1\le s\le k_i$ and
the edge generators $x_i^{w_i}x_j^{w_j}$ with $\{x_i,x_j\}\in E(H)$. Since
$\alpha_{i_1}\le\alpha_{i_s}$ for all $s$ and $\alpha_{i_1}\le w_i$, the
minimum exponent of $x_i$ among these generators is $\alpha_{i_1}$. After relabeling $x_i$ as $x_1$, $y_{i_1}$ as $y_1$, and all remaining
variables as $x_2,\dots,x_N$ for a suitable $N$,
Lemma~\ref{Persistence} applies, and the result follows.
\end{proof}

The following lemma provides another key ingredient in the proof of the main
theorem.
\begin{lemma}\label{lem:Whisker_power}
Let
$R=\mathbb{K}[x_1,\ldots,x_m]$,
$T=R[y_1,\ldots,y_j]$
and \(J\subseteq R\) be a monomial ideal with at least one
minimal generator divisible by \(x_1\). Set
$a=\min\bigl\{\nu_{x_1}(u):
u\in\mathcal{G}(J),\ x_1\mid u\bigr\}$,
where \(\nu_{x_1}(u)\) denotes the exponent of \(x_1\) in \(u\). For $1\leq k\leq j$, set $m_k=x_1^{a_k}y_k^{b_k}$ where $a_k, b_k \ge 1$ and $a_k \le a$. Write $I=JT+(m_1,\ldots,m_j)$.
Let \(t\geq2\) and \(v\notin I^t\) be a monomial such that
\(I^t:v\) is generated by variables. Assume that \(m_k\mid v\)
for at least one \(k\), and choose \(i\) satisfying
$m_i\mid v$ and $a_i=\min\{a_k:m_k\mid v\}$.
Then,
\[
I^t:v=I^{t-1}: v', \quad \text{where} \quad v' = \dfrac{v}{m_i}.
\]
\end{lemma}

\begin{proof}
Let $z\in I^{t-1}:v'$. This implies that $zv'\in I^{t-1}$. Hence $zv=(x_1^{a_i}y_i^{b_i})(zv')\in I^t$ and therefore
$z \in I^t:v$.
For the reverse inclusion, we consider a variable $z\in I^t:v$ as $I^t:v$ is generated by variables. Choose $u_1,\ldots,u_t\in\mathcal G(I)$ such that
$u_1\cdots u_t\mid zv$.
If $u_\ell=x_1^{a_i}y_i^{b_i}$ for some $\ell$, then after removing this factor we obtain a product of $t-1$ generators dividing $zv'$, and hence $z\in I^{t-1}:v'$.
Thus, we may assume that none of the $u_\ell$ equals $x_1^{a_i}y_i^{b_i}$. Since $v=x_1^{a_i}y_i^{b_i}v'$ and no $u_\ell$ contains $y_i$, the product $u_1\cdots u_t$ divides $zx_1^{a_i}v'$.
Again, if no $u_\ell$ is divisible by $x_1$, then $u_1\cdots u_t\mid zv'$, so $z\in I^t:v'\subseteq I^{t-1}:v'$ and we are done. Suppose that some $u_\ell$ is divisible by $x_1$. If $\nu_{x_1}(u_\ell)\ge a_i$,
then
removing $u_\ell$ from the product $u_1 \cdots u_t$ leaves a product of $t-1$ generators dividing $zv'$. Thus, again we have $z\in I^{t-1}:v'$.

Finally, it remains to consider the case in which every factor $u_\ell$
that is divisible by $x_1$ has an exponent of $x_1$ strictly smaller than $a_i$. 
We choose such a factor, say $u_\ell$. By assumption,
$\nu_{x_1}(u_\ell)<a_i$.
Note that \(u_\ell\notin \mathcal G(J)\), since every generator of \(J\) divisible by \(x_1\) has an exponent of \(x_1\) at least \(a\), where \(a\geq a_i\).
Hence,
$u_\ell=x_1^{a_k}y_k^{b_k}$
for some $k$ with $a_k<a_i$.
Again, by the minimality of $a_i$, we have
$x_1^{a_k}y_k^{b_k} \nmid v$. On the other hand,
since $x_1^{a_i}\mid v$ and $a_k<a_i$, we have $x_1^{a_k}\mid v$. As $u_\ell \nmid v$, we have $\nu_{y_k}(v)<b_k$.
Since $u_\ell\mid zv$, we also have $y_k^{b_k}\mid zv$.
As $z$ is a variable and $y_k^{b_k} \nmid v$, it follows that
$z=y_k$ and $\nu_{y_k}(v)=b_k-1$. We claim that $u_\ell$ is the unique generator among
$u_1,\ldots,u_t$ which has an exponent of $x_1$ strictly smaller than $a_i$.
For a contradiction, assume that
$u_r=x_1^{a_h}y_h^{b_h}$ with $a_h<a_i$ for some $1 \le r \le t$ and $r \ne \ell$. If $h = k$, then $\nu_{y_k}(v) \ge 2b_k -1 \ge b_k$ which is a contradiction. Next, if $h \ne k$, then $u_r \mid v$ contradicting the minimality of $a_i$. Hence $u_\ell$ is the unique factor
of this type and is in fact
the only factor among $u_1,\ldots,u_t$ that is divisible by $x_1$.
Furthermore, no other $u_r$ with $r\neq\ell$ contains $y_k$.
Since none of the generators
$u_r$, $r\neq\ell$, contains $x_1$, $y_i$, or $y_k$ and $z=y_k$, we obtain
$\prod_{r\neq\ell}u_r\mid v'$.
Hence
$v'\in I^{t-1}$.
It follows that
$v=x_1^{a_i}y_i^{b_i}v'\in I^t$,
contrary to the assumption that $v\notin I^t$.
Therefore, this case cannot occur and the proof is complete.
\end{proof}

\begin{corollary}\label{rem:whisker_power}
Let $I$ be the ideal defined in Set-up~\ref{Setup:1} and $Q\in\Ass(I^t)$ where $t \ge 2$. Write $Q=I^t:v$ with $v\notin I^t$. If some whisker generator of \(I\) divides \(v\), then $Q\in\Ass(I^{t-1})$.
\begin{proof}
Let  
\(u = x_i^{\alpha_{i_j}}y_{i_j}^{\beta_{i_j}}\) where $1 \le i \le m$ and $1 \le j \le k_i$ such that \(u \mid v\) and $x_i^{\alpha_{i_k}}y_{i_k}^{\beta_{i_k}} \nmid v$ for any $k < j$.
Applying Lemma~\ref{lem:Whisker_power} to $I$, we obtain 
$Q = I^{t-1} : \dfrac{v}{u}$. This implies that $Q \in \Ass(I^{t-1})$.
\end{proof}
\end{corollary}

By the above result, we obtain that in studying new associated primes of $I^t$, it remains to consider witnesses $v$ divisible by no whisker generator of $I$. Before stating our next important result, we establish two auxiliary lemmas that is used in its proof.

\begin{lemma}\label{lem:whisker_order_power}
Let $I$ be a generalized edge ideal satisfying the assumptions and notation of Set-up~\ref{Setup:1}. Suppose that $Q\in\Ass(I^t)$ for some $t \ge 2$ and $Q = I^t\colon v$ for some monomial $v\notin I^t$. If \(y_{i_j}\in Q\) for some \(1\leq i\leq m\) and \(1\leq j\leq k_i\), then \(y_{i_\ell}\in Q\) for all \(1\leq \ell\leq j\).
\end{lemma}

\begin{proof}
Since \(Q=I^t:v\) and \(y_{i_j}\in Q\), we have
$y_{i_j}v\in I^t$. We want to show that \(y_{i_\ell}v\in I^t\) for every \(1\leq \ell\leq j\). As $y_{i_j}$ is a leaf vertex, the only
minimal generator of $I$ that is divisible by $y_{i_j}$ is
$x_i^{\alpha_{i_j}}y_{i_j}^{\beta_{i_j}}$.
Hence, there exist $u_1,\ldots,u_{t-1}\in\mathcal G(I)$ and a monomial
$w$ such that
\[
y_{i_j}v
=
u_1\cdots u_{t-1}
x_i^{\alpha_{i_j}}y_{i_j}^{\beta_{i_j}}w.
\]
This implies that,
\[
v=
u_1\cdots u_{t-1}
x_i^{\alpha_{i_j}}y_{i_j}^{\beta_{i_j}-1}w.
\]
In particular,
$u_1\cdots u_{t-1}x_i^{\alpha_{i_j}}\mid v$. Now, as $\ell \le j$, we have $\alpha_{i_\ell}\le\alpha_{i_j}$. Thus,
$u_1\cdots u_{t-1}x_i^{\alpha_{i_\ell}}\mid v$. 
This further implies that
$u_1\cdots u_{t-1}x_i^{\alpha_{i_\ell}}y_{i_\ell}^{\beta_{i_\ell}}
\mid y_{i_\ell}^{\beta_{i_\ell}}v$. Since the left-hand side is a
product of $t$ minimal generators of $I$, we obtain
$y_{i_\ell}^{\beta_{i_\ell}}v\in I^t$. Therefore
$y_{i_\ell}^{\beta_{i_\ell}}\in I^t:v=Q$. Since $Q$ is prime, it follows
that $y_{i_\ell}\in Q$.
\end{proof}

\begin{lemma}\label{lem:weighted-cancellation}
Let
$L=\bigl(x_i^{w_i}x_j^{w_j}:\{x_i,x_j\}\in E(H)\bigr)$ where $H$ is bipartite. Suppose $x_i \in V(H)$ and $u$ is a monomial which satisfies
$u\in x_i^{w_i}L^{s-1}$
and
$x_i^{w_i}u\in L^s$
for some $s\geq 1$. Then, $u\in L^s$.
\end{lemma}

\begin{proof}
Let
$J=I(H)=(x_ix_j:\{x_i,x_j\}\in E(H))$ be the edge ideal
of $H$. 
Since $H$ is bipartite, by~\cite[Theorem~5.9]{SimisVasconcelosVillarreal1994}
$$J^s=J^{(s)}=\bigcap_{\mathfrak p\in\Min(J)}\mathfrak p^s.$$
By, \cite[Section 4]{mendez2025symbolic}, this gives
$$L^s=\bigcap_{\mathfrak p\in\Min(J)}\mathfrak p_w^s$$ where $\mathfrak p_w=(x_r^{w_r}:x_r\in\mathfrak p)$. We want to show that $u\in\mathfrak p_w^s$ for every
$\mathfrak p\in\Min(J)$. Let $\mathfrak p \in \Min(J)$. Firstly, suppose that $x_i\in\mathfrak p$. Then,
$x_i^{w_i}\in\mathfrak p_w$. Since $J\subseteq\mathfrak p$, we have
$L\subseteq\mathfrak p_w$, and therefore
$x_i^{w_i}L^{s-1}\subseteq
\mathfrak p_w\mathfrak p_w^{s-1}=\mathfrak p_w^s$.
As $u\in x_i^{w_i}L^{s-1}$, it follows that
$u\in\mathfrak p_w^s$.
Next, suppose that $x_i\notin\mathfrak p$. Since
$x_i^{w_i}u\in L^s$, we have
 $x_i^{w_i}u\in\mathfrak p_w^s$. As every monomial generator of \(\mathfrak p_w^s\) involves only variables belonging to \(\mathfrak p\), none of these generators involves \(x_i\). Consequently, if a monomial generator of \(\mathfrak p_w^s\) divides \(x_i^{w_i}u\), it must divide \(u\). Thus,
$u\in\mathfrak p_w^s$. 
Consequently, $u\in\mathfrak p_w^s$ for every
$\mathfrak p\in\Min(J)$ and therefore $u \in L^s$.
\end{proof}

We are now ready to prove one of the main results of this section.

\begin{prop}\label{prop:power-associated-prime}
Let $I$ be a generalized edge ideal satisfying the assumptions and notation of Set-up~\ref{Setup:1}. Suppose that $Q\in\Ass(I^t)$ for some $t \ge 2$ and $Q = I^t\colon v$ for some monomial $v\notin I^t$. Assume that no whisker
generator of $I$ divides $v$ and that $H$ is bipartite. Then,
$Q\in\Ass(I)$.
\end{prop}

\begin{proof}
Since $\sqrt{I^t}=\sqrt I$, we have
$\Min(I^t)=\Min(I)$. Hence, there is nothing to prove if $Q$
is a minimal associated prime of $I^t$. Therefore, assume that $Q$ is an embedded associated prime of $I^t$ and choose
$P\in\Min(I^t)$ with $P\subsetneq Q$.
Let $x_i \in V(H)$ and $y_{i_p}$ be a leaf vertex of $G$ attached to $x_i$. We first claim that if $x_i,y_{i_p}\in Q$, then
$\alpha_{i_p}<w_i$ and $N_G[x_i]\not\subseteq Q$. Indeed, if $y_{i_p} \in Q$, then $y_{i_p}v \in I^t$ and by assumption no whisker generator of $I$ divides
$v$. Thus, any product of $t$ minimal generators of $I$ dividing $y_{i_p}v$
contains the whisker generator
$g_{i_p}=x_i^{\alpha_{i_p}}y_{i_p}^{\beta_{i_p}}$ exactly once, and
all remaining factors are edge generators of $I$. Now, let $L=\bigl(x_i^{w_i}x_j^{w_j}:\{x_i,x_j\}\in E(H)\bigr)$. Then, there exists
$A\in L^{t-1}$ such that
$Ax_i^{\alpha_{i_p}}\mid v$.
Since $x_i\in Q$, we also have $x_iv\in I^t$. Choose a product $B$
of $t$ minimal generators of $I$ such that $B\mid x_iv$. To this end, we consider the following two cases.

\smallskip
\noindent
\textsc{Case 1.}
Suppose that some factor of $B$ is a whisker generator of $I$. Since no
whisker generator of $I$ divides $v$, if some whisker generator appears in $B$, it must be of the form
$x_i^{\alpha_{i_\ell}}y_{i_\ell}^{\beta_{i_\ell}}$ for some $1 \le \ell \le k_i$ and $\nu_{x_i}(v)=\alpha_{i_\ell}-1$. As
$Ax_i^{\alpha_{i_p}}\mid v$, we obtain
$\alpha_{i_p}\leq\alpha_{i_\ell}-1 < w_i$. Moreover if
$y_{i_\ell}\in Q$, then $y_{i_\ell}v \in I^t$. This implies that $x_i^{\alpha_{i_\ell}}y_{i_\ell}^{\beta_{i_\ell}}\mid y_{i_\ell}v$, and therefore $x_i^{\alpha_{i_\ell}}\mid v$. This is a contradiction as $\nu_{x_i}(v)=\alpha_{i_\ell}-1$. Thus, $y_{i_\ell}\notin Q$ and therefore
$N_G[x_i]\not\subseteq Q$.

\smallskip
\noindent
\textsc{Case 2.}
Suppose that every factor of $B$ is an edge generator of $I$.
Then, for some $x_j\in N_H(x_i)$, we write
$B=(x_i^{w_i}x_j^{w_j})C$, where $C \in L^{t-1}$. Hence,
$x_i^{w_i-1}x_j^{w_j}C\mid v$ and therefore
$v\in x_j^{w_j}L^{t-1}$.
Now, if $\alpha_{i_p}=w_i$, then the divisibility
$Ax_i^{\alpha_{i_p}}\mid v$ gives
$v\in x_i^{w_i}L^{t-1}$. Since $B\mid x_iv$ and every factor of $B$ is an edge generator of $I$, we have
$x_iv\in L^t$, and hence $x_i^{w_i}v\in L^t$. By
Lemma~\ref{lem:weighted-cancellation}, $v\in L^t\subseteq I^t$,
a contradiction. Thus $\alpha_{i_p}<w_i$.
Next, to show that $N_G[x_i] \not\subseteq Q$, we claim that $x_j\notin I^t : v$. For a contradiction, assume that $x_jv\in I^t$. We claim that no whisker
generator can occur in a product of $t$ generators of $I$ dividing
$x_jv$. To verify this, assume that $u_q = x_q^{\alpha_{q_r}}y_{q_r}^{\beta_{q_r}} \mid x_jv$ for some $1 \le r \le k_q$. If $q \ne j$, then $u_q \mid v$, which is contrary to our assumption. 
Next, suppose that $q = j$. As $x_j^{w_j} \mid v$ and $\alpha_{j_r} \le w_j$, we obtain $u_j \mid v$ which is again a contradiction.
Hence $x_jv\in L^t$, and therefore
$x_j^{w_j}v\in L^t$. Since
$v\in x_j^{w_j}L^{t-1}$, Lemma~\ref{lem:weighted-cancellation}
again gives $v\in L^t$, a contradiction. Thus $x_j\notin Q$, and
so $N_G[x_i]\not\subseteq Q$. This proves the claim.

We next show that if $x_i\in V(H)$ and $x_i\in Q$, then
$x_i\in P$.
For a contradiction, assume that $x_i \in V(H)$ and $x_i\in Q\setminus P$. Since $P$ corresponds to a minimal vertex
cover of $G$ and $x_i \notin P$, we must have $N_G(x_i) \subseteq P$. Thus, $N_G[x_i]\subseteq Q$ which is a contradiction. Hence if $x_i\in Q$, it implies that $x_i\in P$. Consequently
$Q\setminus P$ consists only of whisker variables.
For every $i$ for which $x_i \in P$ and $Q\setminus P$ contains a whisker attached
to $x_i$, let $t_i=\max\{j:y_{i_j}\in Q\}$. By Lemma~\ref{lem:whisker_order_power},
$y_{i_1},\ldots,y_{i_{t_i}}\in Q$. Now, we show that $i_{t_i}\in \mathcal D_P$.
Firstly, assume that $t_i<k_i$. Then, as $y_{i_{t_i}} \in I^t: v$, we obtain $Ax_i^{\alpha_{i_{t_i}}}\mid v$ for $A\in L^{t-1}$. If
$\alpha_{i_{t_i}}=\alpha_{i_{t_i+1}}$, then
$Ax_i^{\alpha_{i_{t_i+1}}}\mid v$, and therefore
$Ax_i^{\alpha_{i_{t_i+1}}}
y_{i_{t_i+1}}^{\beta_{i_{t_i+1}}}$ divides
$y_{i_{t_i+1}}^{\beta_{i_{t_i+1}}}v$. Hence
$y_{i_{t_i+1}}^{\beta_{i_{t_i+1}}}\in Q$. As $Q$ is a prime ideal, $y_{i_{t_i+1}}\in Q$, contradicting the maximality of $t_i$.
Thus $\alpha_{i_{t_i}}<\alpha_{i_{t_i+1}}$, and
$i_{t_i}\in \mathcal D_P$.
If $t_i=k_i$, then $x_i,y_{i_{k_i}}\in Q$, so the claim gives
$\alpha_{i_{k_i}}<w_i$ and $N_G[x_i]\not\subseteq Q$. Since $x_i$
and all its whiskers belong to $Q$, some
$x_\ell\in N_H(x_i)$ lies outside $Q$, and hence outside $P$.
Therefore $N_H(x_i)\not\subseteq P$, and this implies that $i_{k_i}\in \mathcal D_P$.
Thus
$Q=P+(y_{i_1},\ldots,y_{i_{t_i}}:i\in U)$
for a set $U\subseteq\{i:x_i\in P\}$ with
$i_{t_i}\in \mathcal D_P$ for every $i\in U$. By Theorem~\ref{thm:MutiWhisker},
$Q\in\Ass(I)$.
\end{proof}

It is known by Brodmann~\cite{Brodmann1979} that the set of associated prime ideals $\Ass(I^t)$ of $I^t$, where $I$ is an ideal in a Noetherian ring stabilizes; that is, there exists an integer $t_0$
such that $\Ass(I^t)=\Ass(I^{t+1})$ for all $t \ge t_0$.
The smallest such integer $t_0$, denoted by $\operatorname{astab}(I)$,
is called the \emph{index of stability} for the associated prime ideals of $I$.
In the following theorem, we determine all the associated prime ideals
of $I^t$, where $I$ is a generalized edge ideal of a multi-whiskered graph $G$
on the graph $H$ defined in Set-up~\ref{Setup:1}, with the additional
assumption that $H$ is bipartite. In particular,
we show that $\Ass(I^t)=\Ass(I)$ for all $t\ge2$. This, in turn, shows that $\operatorname{astab}(I)=1$.

\begin{thm}\label{thm:AssPrimes_Powers}
With the notation and assumptions of Set-up~\ref{Setup:1}, let $I$ be a generalized edge ideal whose underlying simple graph $G$ is multi-whiskered on a bipartite graph $H$. Then, $\Ass(I^t)=\Ass(I)$ for every $t\ge 2$.
\end{thm}

\begin{proof}
Let $Q\in\Ass(I)$. By Corollary~\ref{Cor:Persistence}, $I$ satisfies the strong
persistence property of associated primes. By \cite{HerzogQureshi2015}, the strong persistence property implies the persistence property regarding associated primes of $I$. Hence $Q\in\Ass(I^t)$ for every $t\ge2$, and therefore
$\Ass(I)\subseteq\Ass(I^t)$. We prove the reverse inclusion by induction on $t$. The case $t=1$ is
trivial. Suppose that the assertion holds for every $1\le s<t$, and let $Q\in\Ass(I^t)$. Then,
$Q=I^t\colon v$
for some monomial $v\notin I^t$. We consider two cases. First, suppose that some whisker generator of $I$ divides $v$. By
Corollary~\ref{rem:whisker_power},
$Q\in\Ass(I^{t-1})$.
Since $t-1<t$, the induction hypothesis gives $Q\in\Ass(I)$. Next, suppose that no whisker generator of $I$ divides $v$. Then, Proposition~\ref{prop:power-associated-prime} applies directly
and gives $Q\in\Ass(I)$.
Thus, in either case, $Q\in\Ass(I)$. Hence
$\Ass(I^t)\subseteq\Ass(I)$, and consequently
$\Ass(I^t)=\Ass(I)$ for every $t\ge2$.
\end{proof}
Note that the above theorem does not hold if either of the following
conditions is relaxed: $(1)$ there exist $1\le i\le m$ and
$1\le j\le k_i$ such that $\alpha_{i_j}>w_i$; $(2)$
 there exists $1 \le i \le m$ such that the weight of $x_i$ is not uniform in $H$, that is, there exist $x_\ell,x_{\ell'}$ such that
$\{x_i,x_\ell\},\{x_i,x_{\ell'}\}\in E(H)$
and $w_{i,\ell}\ne w_{i,\ell'}$. The necessity of these assumptions in Theorem~\ref{thm:AssPrimes_Powers} is illustrated by the following two
examples. In both examples, the stated claims are verified by computations in Macaulay2 \cite{M2}.

\begin{exmp}
Let $I=(x_1y_{1_1},x_1^2y_{1_2},x_1^2x_2,x_2x_3,
x_2^2y_{2_1},x_3y_{3_1})$. Here
$\alpha_{2_1}>w_{2,3}=w_{2,1}$. Let
$Q=(x_1,x_2,x_3,y_{3_1})$. Then, $Q\in\Ass(I^2)$ but
$Q\notin\Ass(I)$.
\end{exmp}

\begin{exmp}
    Let $I = \l x_1y_{1_1},x_1^2y_{1_2},x_1^3x_2^2,x_2x_3,x_2y_{2_1},x_3y_{3_1} \r$. Here, $w_{2,1} \ne w_{2,3}$. Let $Q = \l x_2, x_3, y_{1_1}, y_{1_2}, y_{2_1}, y_{3_1} \r$. Then, $Q\in\Ass(I^2)$ but $Q\notin\Ass(I)$.
\end{exmp}

The following consequence of Theorem~\ref{thm:AssPrimes_Powers} connects the preceding results on associated primes with the equality of ordinary and symbolic powers defined using all associated primes.

 \begin{corollary}\label{cor:normal-torsion-free}
 With the notation and assumptions of
 Theorem~\ref{thm:AssPrimes_Powers}, the ideal $I$ is normally
 torsion-free. Moreover,
$I^{\langle t\rangle}=I^t$
 for every $t\geq1$.
 \end{corollary}

\begin{proof}
 By Theorem~\ref{thm:AssPrimes_Powers}, we have
 $\Ass(I^t)=\Ass(I)$ for every $t\geq1$. Hence $I$ is normally
 torsion-free. By~\cite[Proposition~5.6]{mendez2025symbolic},
 if $\Ass(I^t)\subseteq\Ass(I)$, then
 $I^{\langle t\rangle}=I^t$. Therefore
 $I^{\langle t\rangle}=I^t$ for every $t\geq1$.
 \end{proof}

We now establish a characterization of normal torsion-freeness
for the class of generalized edge ideals considered in this
article. This characterization gives an analogue of the classical result of
Simis, Vasconcelos and Villarreal
\cite[Theorem~5.9]{SimisVasconcelosVillarreal1994} for a class of non-square-free
monomial ideals which may have embedded associated primes.

\begin{prop}\label{thm:normal-torsion-free}
Let $I$ be a generalized edge ideal whose underlying simple graph $G$ is multi-whiskered on a graph $H$, satisfying the assumptions of Set-up~\ref{Setup:1}. Then, the following conditions
are equivalent.
\begin{enumerate}
    \item[$(1)$] The graph $H$ is bipartite.
    \item[$(2)$] $I$ is normally torsion-free.
\end{enumerate}
\end{prop}
\begin{proof}
The implication $(1)\Rightarrow(2)$ follows from Corollary~\ref{cor:normal-torsion-free}. Next, we show the implication $(2)\Rightarrow(1)$.
Suppose, on the contrary, assume that $H$ is not bipartite and it contains an odd cycle $C$ of length $2k+1$ where 
$V(C) = \{x_1,x_2,\ldots,x_{2k+1}\}$.
Consider the
monomial
\[
v=x_1^{2w_1-1}
\prod_{i=2}^{2k+1}x_i^{w_i}
\prod_{i=1}^{2k+1}\prod_{j=1}^{k_i}
y_{i_j}^{\beta_{i_j}-1}.
\]
We first show that $v\notin I^{k+1}$. For a contradiction, assume that $v \in I^{k+1}$.
Then, there exist $u_1,\ldots,u_{k+1}\in\mathcal{G}(I)$
such that
$u_1\cdots u_{k+1}\mid v$.
By the choice of $v$, no whisker generator of $I$ divides
$v$. Thus, each $u_\ell$ is an edge generator of $I$
corresponding to an edge of $H$ whose endpoints belong
to $V(C)$. Moreover, since $\nu_{x_i}(v)<2w_i$ for every
$1\leq i\leq 2k+1$, the supports of
$u_1,\ldots,u_{k+1}$ are pairwise disjoint. Consequently,
\[
2k+2
=\left|\bigcup_{\ell=1}^{k+1}
\operatorname{supp}(u_\ell)\right|
\leq |V(C)|=2k+1,
\]
which is a contradiction. Hence, $v\notin I^{k+1}$.
Next, we show that
$N_G[x_1]\subseteq\sqrt{I^{k+1}:v}$.
Notice that
\[
\left(\prod_{\ell=1}^{k}
x_{2\ell-1}^{w_{2\ell-1}}
x_{2\ell}^{w_{2\ell}}\right)
x_{2k+1}^{w_{2k+1}}x_1^{w_1}
\mid x_1v.
\]
Thus, $x_1v\in I^{k+1}$, and hence
$x_1\in I^{k+1}:v$.
Now, let $x_j\in N_H(x_1)$. Since
\[
\left(x_1^{w_1}x_j^{w_j}\right)
\prod_{\ell=1}^{k}
\left(x_{2\ell}^{w_{2\ell}}
x_{2\ell+1}^{w_{2\ell+1}}\right)
\mid x_j^{w_j}v,
\]
we obtain $x_j^{w_j}v\in I^{k+1}$.
Consequently, $x_j\in\sqrt{I^{k+1}:v}$.
Finally, let $y_{1_j}$ be a whisker vertex attached to
$x_1$, where $1\leq j\leq k_1$. Since
$\alpha_{1_j}\leq w_1\leq 2w_1-1$, we have
\[
\left(x_1^{\alpha_{1_j}}y_{1_j}^{\beta_{1_j}}\right)
\prod_{\ell=1}^{k}
\left(x_{2\ell}^{w_{2\ell}}
x_{2\ell+1}^{w_{2\ell+1}}\right)
\mid y_{1_j}v.
\]
Thus, $y_{1_j}v\in I^{k+1}$, and hence
$y_{1_j}\in I^{k+1}:v$. Therefore, $N_G[x_1]\subseteq\sqrt{I^{k+1}:v}$.
Since $v\notin I^{k+1}$, the ideal $I^{k+1}:v$ is a 
proper ideal and $\Ass(I^{k+1}:v) \ne \emptyset$. Now, if 
$Q\in\operatorname{Ass}(I^{k+1}:v)$, then by \cite[Lemma 3.3]{ha2010embedded}
$Q\in\operatorname{Ass}(I^{k+1})$.
On the other hand, since
$N_G[x_1]\subseteq\sqrt{I^{k+1}:v}\subseteq Q$,
by Lemma~\ref{lem1:embdprimes}(3), we have $Q\notin\operatorname{Ass}(I)$.
Hence, $I$ is not normally torsion-free. This completes
the proof.
\end{proof}

\bibliographystyle{alpha}
\bibliography{ref.bib}

@article{Brodmann1979,
  author  = {Brodmann, Markus},
 title = {Asymptotic stability of {$\operatorname{Ass}(M/I^nM)$}},
  journal = {Proceedings of the American Mathematical Society},
  volume  = {74},
  number  = {1},
  pages   = {16--18},
  year    = {1979},
  doi     = {10.2307/2042097}
}

@article{ChenMoreySung2002,
  author  = {Chen, Janet and Morey, Susan and Sung, Angela},
  title   = {The stable set of associated primes of the ideal of a graph},
  journal = {Rocky Mountain Journal of Mathematics},
  volume  = {32},
  number  = {1},
  pages   = {71--89},
  year    = {2002},
  doi     = {10.1216/rmjm/1030539608}
}

@article{HerzogQureshi2015,
  author  = {Herzog, J{\"u}rgen and Qureshi, Ayesha Asloob},
  title   = {Persistence and Stability Properties of Powers of Ideals},
  journal = {Journal of Pure and Applied Algebra},
  volume  = {219},
  number  = {3},
  pages   = {530--542},
  year    = {2015},
  doi     = {10.1016/j.jpaa.2014.05.011}
}

@article{SimisVasconcelosVillarreal1994,
  author  = {Simis, Aron and Vasconcelos, Wolmer V. and Villarreal, Rafael H.},
  title   = {On the ideal theory of graphs},
  journal = {Journal of Algebra},
  volume  = {167},
  number  = {2},
  pages   = {389--416},
  year    = {1994},
  doi     = {10.1006/jabr.1994.1227}
}

@article{francisco2011colorings,
  title={Colorings of hypergraphs, perfect graphs, and associated primes of powers of monomial ideals},
  author={Francisco, Christopher A and H{\`a}, Huy T{\`a}i and Van Tuyl, Adam},
  journal={Journal of Algebra},
  volume={331},
  number={1},
  pages={224--242},
  year={2011},
  publisher={Elsevier}
}

@article{ha2010embedded,
  title={Embedded associated primes of powers of square-free monomial ideals},
  author={H{\`a}, Huy T{\`a}i and Morey, Susan},
  journal={Journal of pure and applied algebra},
  volume={214},
  number={4},
  pages={301--308},
  year={2010},
  publisher={Elsevier}
}

@article{morey2012edge,
  title={Edge ideals: algebraic and combinatorial properties},
  author={Morey, Susan and Villarreal, Rafael H},
  journal={Progress in commutative algebra},
  volume={1},
  pages={85--126},
  year={2012},
  publisher={de Gruyter Berlin}
}

@article{lam2019associated,
  title={Associated primes of powers of edge ideals and ear decompositions of graphs},
  author={Lam, Ha and Trung, Ngo},
  journal={Transactions of the American Mathematical Society},
  volume={372},
  number={5},
  pages={3211--3236},
  year={2019}
}

@article{das2024equality,
  title={Equality of ordinary and symbolic powers of some classes of monomial ideals},
  author={Das, Kanoy Kumar},
  journal={Graphs and Combinatorics},
  volume={40},
  number={1},
  pages={12},
  year={2024},
  publisher={Springer}
}

@incollection{gimenez2018symbolic,
  title={Symbolic powers of monomial ideals and Cohen-Macaulay vertex-weighted digraphs},
  author={Gimenez, Philippe and Mart{\'\i}nez-Bernal, Jos{\'e} and Simis, Aron and Villarreal, Rafael H and Vivares, Carlos E},
  booktitle={Singularities, Algebraic Geometry, Commutative Algebra, and Related Topics: Festschrift for Antonio Campillo on the Occasion of his 65th Birthday},
  pages={491--510},
  year={2018},
  publisher={Springer}
}

@article{ha2019edge,
  title={Edge ideals of oriented graphs},
  author={H{\`a}, Huy T{\`a}i and Lin, Kuei-Nuan and Morey, Susan and Reyes, Enrique and Villarreal, Rafael H},
  journal={International Journal of Algebra and Computation},
  volume={29},
  number={03},
  pages={535--559},
  year={2019},
  publisher={World Scientific}
}

@article{Pitones_Reyes_Toledo_2019, 
title={Monomial Ideals of Weighted Oriented Graphs}, volume={26}, 
url={https://www.combinatorics.org/ojs/index.php/eljc/article/view/v26i3p44}, 
DOI={10.37236/8479}, 
number={3}, 
journal={The Electronic Journal of Combinatorics}, 
author={Pitones, Yuriko and Reyes, Enrique and Toledo, Jonathan}, year={2019}, month={Aug.}, pages={P3.44} }

@article{bordoloi2026support,
  title={Support-2 Monomial Ideals that are Simis},
  author={Bordoloi, Paromita and Das, Kanoy Kumar and Kumar, Rajiv},
  journal={Journal of Algebraic Combinatorics},
  volume={63},
  number={3},
  pages={40},
  year={2026},
  publisher={Springer}
}

@article{villarreal1990cohen,
  title={Cohen-macaulay graphs},
  author={Villarreal, Rafael H},
  journal={Manuscripta Mathematica},
  volume={66},
  number={1},
  pages={277--293},
  year={1990},
  publisher={Springer}
}

@article{martinez2012associated,
  title={Associated primes of powers of edge ideals},
  author={Mart{\'\i}nez-Bernal, Jos{\'e} and Morey, Susan and Villarreal, Rafael H},
  journal={Collectanea mathematica},
  volume={63},
  number={3},
  pages={361--374},
  year={2012},
  publisher={Springer}
}

@article{hien2015saturation,
  title={Saturation and associated primes of powers of edge ideals},
  author={Hien, Ha Thi Thu and Lam, Ha Minh and Trung, Ngo Viet},
  journal={Journal of Algebra},
  volume={439},
  pages={225--244},
  year={2015},
  publisher={Elsevier}
}

@book{herzog2011monomial,
  author    = {Herzog, J{\"u}rgen and Hibi, Takayuki},
  title     = {Monomial Ideals},
  series    = {Graduate Texts in Mathematics},
  volume    = {260},
  publisher = {Springer},
  year      = {2011},
  doi       = {10.1007/978-0-85729-106-6}
}

@article{mendez2025symbolic,
  title={Symbolic powers: Simis and weighted monomial ideals},
  author={M{\'e}ndez, Fernando O and Vaz Pinto, Maria and Villarreal, Rafael H},
  journal={Journal of Algebra and Its Applications},
  volume={24},
  number={13n14},
  pages={2541001},
  year={2025},
  publisher={World Scientific}
}

@article{bordoloi2026mendez,
  title={The Mendez-Pinto-Villarreal Conjecture for some classes of monomial ideals},
  author={Bordoloi, Paromita and Das, Kanoy Kumar and Kumar, Rajiv},
  journal={arXiv preprint arXiv:2607.25683},
  year={2026}
}

@article{cooper2017symbolic,
  title={Symbolic powers of monomial ideals},
  author={Cooper, Susan M and Embree, Robert JD and H{\`a}, Huy T{\`a}i and Hoefel, Andrew H},
  journal={Proceedings of the Edinburgh Mathematical Society},
  volume={60},
  number={1},
  pages={39--55},
  year={2017},
  publisher={Cambridge University Press}
}

@Misc{M2,
          author = {Grayson, Daniel R. and Stillman, Michael E.},
          title = {Macaulay2, a software system for research in algebraic geometry},
          howpublished = {Available at \url{http://www2.macaulay2.com}}
        }
\end{document}